\documentclass[11pt,reqno]{amsart}
\usepackage{amssymb}
\usepackage{microtype}
\usepackage[margin=1.1in]{geometry}
\newtheorem{theorem}{Theorem}[section]
\newtheorem{lemma}[theorem]{Lemma}
\newtheorem{corollary}[theorem]{Corollary}
\newcommand{\F}{\mathcal F}
\newcommand{\NP}{\mathrm{NP}_3}
\newcommand{\del}{\setminus}
\newcommand{\sd}{\mathbin{\triangle}}
\newcommand{\two}{\mathbin{\oplus_2}}
\newcommand{\cy}{D(C_5)}
\title{Even delta-matroids with small beta invariants}
\author[Zhuo Li]{Zhuo Li$^{*}$}
\address{School of Mathematical Sciences, Xiamen University}
\email{lzhuo@stu.xmu.edu.cn}
\author[Jiaxin Xie]{Jiaxin Xie}
\address{School of Mathematical Sciences, Xiamen University}
\email{jiaxinxie@stu.xmu.edu.cn}
\email{}
\thanks{$^{*}$Corresponding author.}
\date{}

\begin{document}
\begin{abstract}
We classify the even delta-matroids $D$ with $|\beta(D)|=2$
or $3$. The two classes are obtained from three and six
delta-matroids, respectively, by twists and $2$-sums with
series-parallel delta-matroids. When deleting an element disconnects a connected even delta-matroid $D$, we give a 2-sum decomposition of $D$ into a series-parallel network and connected proper minors $N_1,\ldots,N_s$ satisfying $|\beta(D)|=\prod_{i=1}^s|\beta(N_i)|$. The decomposition also gives
a reduction for every prime value of $|\beta(D)|$.
\end{abstract}
\maketitle
\section{Introduction}

For a matroid $M$, Crapo's beta invariant $\beta(M)$ is the coefficient of $x^1y^0$ in its Tutte polynomial $T(M;x,y)$.
For matroids on at least two elements, Crapo \cite{Crapo} proved
that $\beta(M)>0$ if and only if $M$ is connected and Brylawski \cite{Bry}
proved that $\beta(M)=1$ if and only if $M$ is a
\emph{series-parallel network}. These are the matroids
obtained from $U_{1,2}$ by a possibly empty sequence of series
and parallel extensions.
Oxley \cite{Ox} subsequently characterized all matroids
with beta invariant at most four.

A delta-matroid $D=(E,\F)$ consists of a finite ground set and a
nonempty family of subsets, called feasible sets, satisfying the
symmetric exchange axiom \cite{Bou}. If the feasible sets all have the
same size, they are the bases of a matroid. If their sizes all have
the same parity, $D$ is called \emph{even}.
For example, the edge sets of the spanning quasi-trees of a connected orientable ribbon graph form the feasible sets of an even delta-matroid \cite{CMNR}.
For a connected plane graph, these quasi-trees are precisely the spanning trees, so this construction recovers the cycle matroid.

Ellis-Monaghan, Goodall, Moffatt, Noble and Vena
\cite{EGMNV} defined the beta invariant
$\beta(D)$ of a delta-matroid $D$ as the coefficient of $x^1y^0$
in its Tutte polynomial $T(D;x,y)$. For even delta-matroids
this coefficient can be negative. For example, the delta-matroid
on $\{1,2\}$ with feasible sets $\varnothing$ and $\{1,2\}$
has Tutte polynomial $2xy-x-y$ \cite{EGMNV}. We therefore set
$b(D)=|\beta(D)|$.
For a matroid $M$ on at least two elements, $b(M)=\beta(M)$.

For $A\subseteq E$, the \emph{twist} $D*A$ replaces each feasible
set $F$ of $D$ by its symmetric difference with $A$.
We call a twist of a series-parallel network a \emph{series-parallel delta-matroid}.
Ellis-Monaghan et al. \cite{EGMNV} showed that for an even delta-matroid $D$ on at least two elements, $b(D)=0$ if and only if $D$ is disconnected, and $b(D)=1$ if and only if $D$ is series-parallel.

We classify the next two cases, $b(D)=2$ and $b(D)=3$.
Both twisting and taking a 2-sum with a series-parallel delta-matroid preserve $b$.
Our main results show that these operations suffice to generate each class from a finite list.

Here $\NP$ is the delta-matroid on three elements whose feasible sets are all subsets of even size, and $M(K_4)$ is the cycle matroid of the complete graph on four vertices.

\begin{theorem}\label{two}
Let $D$ be an even delta-matroid with at least two elements. Then
$b(D)=2$ if and only if $D$ can be obtained, up to isomorphism, from
one of
\[
 \NP,\qquad U_{2,4},\qquad M(K_4)
\]
by a sequence of twists and $2$-sums with series-parallel delta-matroids.
\end{theorem}

For $b(D)=3$, Oxley's classification contributes four matroids
up to duality. Here $F_7$ is the Fano matroid, $W_4$ is the wheel
with four spokes, and $\mathcal W^3$ is the rank-three whirl.
Two further delta-matroids occur.
The first, $S_4$, is the delta-matroid on four elements
whose feasible sets are precisely the subsets of size zero
or two. The second, $\cy$, is the delta-matroid associated
with the adjacency matrix of the cycle $C_5$ over $\mathbb F_2$.

\begin{theorem}\label{three}
Let $D$ be an even delta-matroid with at least two elements. Then
$b(D)=3$ if and only if $D$ can be obtained, up to isomorphism, from
one of
\[
 U_{2,5},\qquad F_7,\qquad M(W_4),\qquad
 \mathcal W^3,\qquad S_4,\qquad \cy
\]
by a sequence of twists and $2$-sums with series-parallel delta-matroids.
\end{theorem}

The main ingredient in the proofs of Theorems~\ref{two}
and~\ref{three} is a decomposition theorem for connected
even delta-matroids $D$ such that $D\del e$ is disconnected
for some $e\in E(D)$. Together with the product formula for
$2$-sums, this theorem reduces the classification for prime
values of $b(D)$ to connected even delta-matroids $N$ such
that both $N\del e$ and $N/e$ are connected for every
$e\in E(N)$. We then complete the classification for
$b(D)=2$ and $b(D)=3$ by analysing the minors of $N$.

The paper is organized as follows.
Section~2 introduces the necessary definitions and preliminary
results. Section~\ref{decomposition} establishes the product
formula for $2$-sums and the decomposition theorem, together
with a reduction for prime values of $b$.
Section~\ref{classification} is devoted to the proofs of
Theorems~\ref{two} and~\ref{three}.

\section{Preliminaries}\label{preliminaries}
We follow \cite{OxBook} for matroids and \cite{CCN,CMNR} for
delta-matroids. All ground sets are finite.

For sets $A$ and $B$, write $A\sd B=(A\del B)\cup(B\del A)$.
A \emph{delta-matroid} is a pair $D=(E,\F)$, where $E=E(D)$
and $\F=\F(D)$ is a nonempty family of subsets of $E$ satisfying
the \emph{symmetric exchange axiom}. For any $F,G\in\F$ and
$u\in F\sd G$, this axiom requires the existence of a
$v\in F\sd G$ such that $F\sd\{u,v\}\in\F$. It allows $v=u$.
The members of $\F$ are the \emph{feasible sets} of $D$.
We say that $D$ is \emph{even} if the sizes of its feasible sets
all have the same parity. A delta-matroid that is not even is called \emph{odd}. An \emph{isomorphism} of delta-matroids is a bijection
of their ground sets that maps one family of feasible sets onto
the other.

\begin{lemma}[{\cite{Wen}}]\label{strong-exchange}
Let $D$ be an even delta-matroid, let $F,G\in\F(D)$ and let
$u\in F\sd G$. There exists $v\in(F\sd G)\del\{u\}$ such that
both $F\sd\{u,v\}$ and $G\sd\{u,v\}$ are feasible.
\end{lemma}

For $A\subseteq E$, the \emph{twist} of $D$ by $A$ is
$D*A=(E,\{F\sd A:F\in\F\})$.
We have $(D*A)*B=D*(A\sd B)$. In particular, twisting twice by the
same set recovers $D$. The \emph{dual} is $D^*=D*E$. We abbreviate
$D*\{e\}$ to $D*e$. Every twist of an even delta-matroid is even.

An element $e$ is a \emph{loop} if no feasible set contains it and a
\emph{coloop} if every feasible set contains it. If $e$ is neither,
the \emph{deletion} $D\del e$ and the \emph{contraction} $D/e$ have
ground set $E\del\{e\}$ and respective feasible set families
$\{F\in\F:e\notin F\}$ and $\{F\del\{e\}: F\in\F,\ e\in F\}$.
For a loop or a coloop both families are $\{F\del\{e\}:F\in\F\}$.
A \emph{minor} is obtained by a sequence of deletions and contractions.
It is \emph{proper} if at least one element is removed. Deletions and contractions on distinct elements commute \cite{BD}, and minors of even
delta-matroids are even \cite{CCN}. We write $D\del A$ and $D/A$
for deletion and contraction of all elements of $A$, respectively.
The \emph{restriction} of $D$ to $X\subseteq E$ is
$D|X=D\del(E\del X)$.

\begin{lemma}[{\cite{BCN}}]
\label{minor-trace}
Let $D=(E,\F)$ be a delta-matroid. Let $Y,Z\subseteq E$ be
disjoint. If some feasible set contains $Y$ and is disjoint
from $Z$, then
\begin{equation}\label{fixed}
 \F((D/Y)\del Z)=
 \{F\del Y:F\in\F(D),\ Y\subseteq F\subseteq E\del Z\}.
\end{equation}
Conversely, every minor of $D$ can be written as $(D/Y)\del Z$
for disjoint sets $Y$ and $Z$ satisfying this condition.
\end{lemma}

For $X\subseteq E$, put $\F_X(D)=\{F\in\F(D):F\subseteq X\}$.
If $\F_X(D)\ne\varnothing$,
taking $Y=\varnothing$ and $Z=E\del X$ in \eqref{fixed} gives
\begin{equation}\label{restriction}
    \F(D|X)=\F_X(D).
\end{equation}

\begin{lemma}[{\cite{CMNR}}]
\label{twist-minors}
Let $D=(E,\F)$ be a delta-matroid and let $A\subseteq E$.
For $e\in E\del A$, deletion and contraction of $e$ commute with twisting
by $A$. For $e\in A$ we have
\[
 (D*A)\del e=(D/e)*(A\del\{e\}),\qquad
 (D*A)/e=(D\del e)*(A\del\{e\}).
\]
In particular, every minor of a twist of $D$ is a twist of
a minor of $D$.
\end{lemma}

For $D_i=(E_i,\F_i)$ with disjoint ground sets, the \emph{direct sum}
$D_1\oplus D_2$ has ground set $E_1\cup E_2$ and feasible sets
$F_1\cup F_2$ with $F_i\in\F_i$. A delta-matroid is \emph{connected}
if it cannot be written as a direct sum of two delta-matroids on
nonempty ground sets. The \emph{components} of $D$ are the summands in its decomposition as a direct sum of connected delta-matroids on nonempty ground sets. Twisting acts separately
on the summands and preserves connectivity \cite{CCN}.
A loop or a coloop forms a one-element component. Conversely,
a one-element component of an even delta-matroid consists of a
loop or a coloop.

For $F\in\F(D)$, the \emph{fundamental graph} of an even
delta-matroid $D$ at $F$ is the simple graph on $E(D)$ in
which distinct elements $u$ and $v$ are adjacent if and only
if $F\sd\{u,v\}\in\F(D)$.

\begin{lemma}[{\cite{CCN}}]
\label{fundamental-connected}
Let $D$ be an even delta-matroid and let $F\in\F(D)$.
The vertex sets of the components of the fundamental graph
of $D$ at $F$ are the ground sets of the components of $D$.
In particular, this graph is connected if and only if $D$ is
connected.
\end{lemma}

A delta-matroid whose feasible sets all have the same size is
a matroid. Its feasible sets are called \emph{bases}. A set is
\emph{independent} if it is contained in a basis and \emph{dependent}
otherwise. The \emph{rank} $r_M(A)$ of a set $A$ in a matroid $M$ is the
maximum size of an independent subset of $A$. A \emph{circuit} is a
minimal dependent set, and a \emph{cocircuit} is a circuit of the dual,
whose bases are the complements of the bases of $M$. The
\emph{uniform matroid} $U_{r,n}$ has all $r$-subsets of an $n$-element
set as bases. In particular, the only circuit of $U_{s,s+1}$ is its
whole ground set.

For a graph $G$, the \emph{cycle matroid} $M(G)$ has ground
set $E(G)$. Its bases are the edge sets of the maximal spanning
forests of $G$. We write $K_n$ and $C_n$ for the complete graph
and the cycle on $n$ vertices, respectively.

Let $e\in E(M)$ and $f\notin E(M)$. A \emph{parallel extension}
of $M$ at $e$ adds $f$ to give a matroid $N$ with $N\del f=M$
and $\{e,f\}$ a circuit. A \emph{series extension} at $e$ gives
$N/f=M$ with $\{e,f\}$ a cocircuit. A \emph{series-parallel extension}
is obtained by a possibly empty sequence of these operations.
We call a series-parallel extension of $U_{1,2}$ a
\emph{series-parallel network} \cite{Ox}. A twist of such a
network is a \emph{series-parallel delta-matroid} \cite{EGMNV}.

For every $s\geq 1$, the matroid $U_{s,s+1}$ is a series-parallel
network. Indeed, the cycle with $s+1$ edges is obtained from two
parallel edges by $s-1$ subdivisions. Each subdivision gives a
series extension of the cycle matroid.

Let $D_1=(E_1,\F_1)$ and $D_2=(E_2,\F_2)$ be even
delta-matroids such that $E_1\cap E_2=\{p\}$.
Suppose that $p$ is neither a loop nor a coloop
in either delta-matroid.
The \emph{$2$-sum} of $D_1$ and $D_2$ along $p$,
denoted by $D_1\two D_2$, is the delta-matroid
with ground set $(E_1\cup E_2)\del\{p\}$ and
feasible set family
\[
 \bigl\{(F_1\cup F_2)\del\{p\}:
 F_1\in\F_1,\ F_2\in\F_2,\ p\in F_1\sd F_2\bigr\}.
\]
Thus $p$ belongs to exactly one of the two chosen feasible sets.
This $2$-sum is even \cite{MNT}.

\begin{lemma}[{\cite{OxBook}}]
\label{extensions}
Let $M$ be a matroid and let $p\in E(M)$ be neither a loop
nor a coloop. Up to isomorphism, the parallel and series
extensions of $M$ at $p$ are $M\two U_{1,3}$ and $M\two U_{2,3}$,
respectively, where both $2$-sums are taken along $p$.
\end{lemma}

The \emph{wheel} $W_r$ is obtained
from a cycle of length $r$, called the rim, by joining a new vertex
to each rim vertex. The new edges are the spokes. The bases of the
\emph{rank-three whirl} $\mathcal W^3$ are the spanning trees of
$W_3$, regarded as edge sets, together with the edge set of the rim.
The \emph{Fano matroid} $F_7$ has as elements the seven nonzero vectors
of $\mathbb F_2^3$ and as bases the linearly independent triples,
where $\mathbb F_2$ is the field of two elements.

For a finite set $X$, let $\binom{X}{j}$ denote the family of
its $j$-element subsets. The set system
$\bigl(X,\{\varnothing\}\cup\binom{X}{2}\bigr)$ is $\NP$ when
$|X|=3$ and $S_4$ when $|X|=4$, up to isomorphism. We use the
notation of \cite{EGMNV} and \cite{CMNR}, respectively.

For a simple graph $G$, let $A$ be its adjacency matrix over
$\mathbb F_2$. For $X\subseteq V(G)$, let $A[X]$ denote the
principal submatrix indexed by $X$. The delta-matroid $D(G)$
has ground set $V(G)$ and feasible sets those $X$ for which
$A[X]$ is nonsingular \cite{BD,CMNR}. We regard the empty matrix
as nonsingular.

Let $V=V(C_5)$ and let $A$ be the adjacency matrix of
$C_5$ over $\mathbb F_2$.
For distinct vertices $u,v\in V$, the principal submatrix
$A[\{u,v\}]$ is nonsingular if and only if $u$ and $v$
are adjacent in $C_5$.
Each induced subgraph on four vertices is a path whose
adjacency matrix has determinant one. Since $A$ is symmetric
with zero diagonal over $\mathbb F_2$, its principal submatrices
are alternating and have even rank. Hence those of odd order
are singular.
Consequently,
\begin{equation}\label{cycle-sets}
 \F(\cy)=
 \{\varnothing\}
 \cup\{\{u,v\}:uv\in E(C_5)\}
 \cup\binom{V}{4}.
\end{equation}

For a delta-matroid $D=(E,\F)$ write
\[
 r_-(D)=\min_{F\in\F}|F|,\qquad r_+(D)=\max_{F\in\F}|F|,
 \qquad w(D)=r_+(D)-r_-(D).
\]
For even $D$, its width $w(D)$ is even and
$\sigma(A)=(r_-(D|A)+r_+(D|A))/2$ is an integer for every $A\subseteq E$.
Following \cite{CMNR,EGMNV}, we write the \emph{Tutte polynomial} of $D$ as
\[
 T(D;x,y)=\sum_{A\subseteq E}(x-1)^{\sigma(E)-\sigma(A)}
                         (y-1)^{|A|-\sigma(A)}.
\]
For a matroid $M$, we have $\sigma(A)=r_M(A)$, so this definition
gives the usual matroid Tutte polynomial. We write $[x^iy^j]$
and $[x^i]$ for coefficient extraction. For $|E|\geq 2$, we use
$\beta(D)=[x^1y^0]T(D;x,y)$ and $b(D)=|\beta(D)|$.

\begin{lemma}[{\cite{EGMNV}}]
\label{beta-zero-one}
Let $D$ be an even delta-matroid on at least two elements. Then
$[x^0y^1]T(D;x,y)=\beta(D)$ and $b(D)=(-1)^{w(D)/2}\beta(D)$.
Moreover, $b(D)>0$ if and only if $D$ is connected, and $b(D)=1$
if and only if $D$ is series-parallel.
\end{lemma}

\section{$2$-sums and decomposition}\label{decomposition}

Let $D=(E,\F)$ be a delta-matroid. For $A\subseteq E$,
write $d_D(A)=\min_{F\in\F}|A\sd F|$. We use the specialization
$q(D;x)=\sum_{A\subseteq E}(x-1)^{d_D(A)}$
of the transition polynomial. It is $q_1(D)(x-1)$ in the notation
of Brijder and Hoogeboom \cite{BH}.

\begin{lemma}[{\cite{BH,MNT}}]
\label{q-identities}
Let $D$ be an even delta-matroid on a nonempty ground set $E$.
For every $A\subseteq E$,
\begin{equation}\label{qknown}
    q(D*A;x)=q(D;x),\qquad q(D;0)=0.
\end{equation}
The diagonal specialization of the Tutte polynomial is
$T(D;x,x)=(x-1)^{w(D)/2}q(D;x)$.
\end{lemma}

\begin{lemma}\label{linear}
Let $D$ be an even delta-matroid on at least two elements.
For every $A\subseteq E(D)$, we have
\begin{equation}\label{dist}
    [x]q(D;x)=2b(D),\qquad b(D*A)=b(D).
\end{equation}
\end{lemma}

\begin{proof}
By Lemma~\ref{beta-zero-one}, the coefficient of $x$ in
$T(D;x,x)$ is $2\beta(D)$. Since $q(D;0)=0$, the diagonal
identity in Lemma~\ref{q-identities} gives
$2\beta(D)=(-1)^{w(D)/2}[x]q(D;x)$.
The sign formula in Lemma~\ref{beta-zero-one} gives the first
identity in \eqref{dist}. The second follows from the first
and \eqref{qknown}.
\end{proof}

The twist invariance in \eqref{dist} also relates the sign of $\beta$ to the \emph{twist polynomial} $\sum_{A\subseteq E}z^{w(D*A)}$ introduced by Yan and Jin \cite{YJ22}.
For the characterization of delta-matroids whose twist polynomials are monomials, see Yan and Jin \cite{YJ22,YJ26} and Yuschak \cite{Y24}.
For a connected even delta-matroid $D$ on at least two elements, Lemma~\ref{beta-zero-one} and \eqref{dist} give
\[
 \beta(D*A)=(-1)^{w(D*A)/2}b(D).
\]
The following lemma specializes the deletion--contraction and 2-sum formulas for the transition polynomial \cite{BH, MNT}.
We give a direct proof for completeness.

\begin{lemma}
\label{transition-sum}
Let $D$ be an even delta-matroid and let $p$ be neither a loop
nor a coloop of $D$. Then
\begin{equation}\label{sumq}
    q(D;x)=q(D\del p;x)+q(D/p;x).
\end{equation}
Suppose that $D_1$ and $D_2$ are even delta-matroids with
$E(D_1)\cap E(D_2)=\{p\}$ and that $p$ is neither a loop nor
a coloop in either delta-matroid. For $i=1,2$, put
$A_i=q(D_i\del p;x)$ and $B_i=q(D_i/p;x)$.
There are unique polynomials $u,v\in\mathbb Z[x]$ satisfying
\begin{equation}\label{weights}
 (x-1)u+v=A_2,\qquad u+(x-1)v=B_2.
\end{equation}
With these polynomials,
\begin{equation}\label{weightq}
 q(D_1\two D_2;x)=A_1u+B_1v.
\end{equation}
\end{lemma}

\begin{proof}
Write $t=x-1$. For $X\subseteq E(D)\setminus\{p\}$, put
\[
   a(X)=d_{D\setminus p}(X),\qquad c(X)=d_{D/p}(X).
\]
For any $F\in\F(D)$, choose $G\in\F(D)$ with $p\in F\triangle G$.
Such a $G$ exists since $p$ is neither a loop nor a coloop.
By symmetric exchange and evenness, $F\triangle\{p,v\}$ is feasible
for some $v\ne p$. Thus every feasible set of either minor differs
from some feasible set of the other by one element.
Hence $|a(X)-c(X)|\le 1$. The feasible sets of the two minors have
opposite parities, so $|a(X)-c(X)|=1$. Consequently,
\begin{align*}
   d_D(X)&=\min\{a(X),1+c(X)\}=a(X),\\
   d_D(X\cup\{p\})&=\min\{1+a(X),c(X)\}=c(X).
\end{align*}
Summing the corresponding powers of $t$ gives \eqref{sumq}.

For $i=1,2$ and $X_i\subseteq E(D_i)\setminus\{p\}$, put
$a_i=d_{D_i\setminus p}(X_i)$ and $c_i=d_{D_i/p}(X_i)$.
By the definition of the 2-sum and $|a_i-c_i|=1$,
\begin{align*}
 d_{D_1\oplus_2 D_2}(X_1\cup X_2)
 &=\min\{a_1+c_2,c_1+a_2\}\\
 &=\begin{cases}
     a_1+c_2 & \text{if } a_2=c_2+1,\\
     c_1+a_2 & \text{if } c_2=a_2+1.
    \end{cases}
\end{align*}
Set
\[
 u=\sum_{X_2:\,a_2=c_2+1}t^{c_2},\qquad
 v=\sum_{X_2:\,c_2=a_2+1}t^{a_2}.
\]
Then $A_2=tu+v$ and $B_2=u+tv$, giving \eqref{weights}.
Since $t^2-1=x(x-2)\ne 0$ in $\mathbb Z[x]$, this polynomial
solution is unique. Summing over $X_1,X_2$ gives \eqref{weightq}.
\end{proof}

\begin{lemma}\label{prod}
Let $D_1$ and $D_2$ be even delta-matroids with
$E(D_1)\cap E(D_2)=\{p\}$. If $p$ is neither a loop nor a
coloop in either delta-matroid, then
$b(D_1\two D_2)=b(D_1)b(D_2)$.
Moreover, $D_1\two D_2$ is connected if and only if both $D_1$
and $D_2$ are connected.
\end{lemma}

\begin{proof}
Use the notation of Lemma~\ref{transition-sum}.
Since $p$ is neither a loop nor a coloop, each $D_i$ has at least
two elements. Thus $D_i\del p$ and $D_i/p$ have nonempty ground
sets. By \eqref{qknown}, $A_i(0)=B_i(0)=0$ for $i=1,2$.
Setting $x=0$ in the first equation of \eqref{weights} gives
$u(0)=v(0)$. Adding the two equations and using \eqref{sumq}
gives
$x(u+v)=A_2+B_2=q(D_2;x)$.
Comparing coefficients of $x$ and applying \eqref{dist}, we obtain
$u(0)+v(0)=2b(D_2)$. Thus $u(0)=v(0)=b(D_2)$.

The $2$-sum has at least two elements. By \eqref{dist},
\eqref{weightq} and \eqref{sumq},
\begin{align*}
    2b(D_1\two D_2)
        &=[x](A_1u+B_1v)\\
        &=u(0)[x]A_1+v(0)[x]B_1\\
        &=b(D_2)[x]q(D_1;x)\\
        &=2b(D_1)b(D_2).
\end{align*}
The assertion about connectivity now follows from
Lemma~\ref{beta-zero-one}.
\end{proof}

Let $D$ be a connected even delta-matroid on at least three
elements and let $e\in E(D)$. Since $e$ is neither a loop nor
a coloop, \eqref{sumq} applies. Both minors have at least two
elements. Taking the coefficient of $x$ and applying
Lemma~\ref{linear} gives
\begin{equation}\label{rec}
    b(D)=b(D\del e)+b(D/e).
\end{equation}

\begin{lemma}[{\cite{CCN}}]
\label{splitter}
Let $D$ be a connected even delta-matroid and let $H$ be a
connected minor of $D$. For every $e\in E(D)\del E(H)$, at
least one of $D\del e$ and $D/e$ is connected and has $H$ as
a minor.
\end{lemma}

The following proof adapts an argument of Ellis-Monaghan et al.\ \cite{EGMNV}.

\begin{corollary}\label{connected}
Let $D$ be a connected even delta-matroid and let $H$ be a
connected minor of $D$ on at least two elements. Then
$b(H)\leq b(D)$. If $D\del e$ and $D/e$ are connected for
every $e\in E(D)$, the inequality is strict whenever $H$ is
a proper minor.
\end{corollary}

\begin{proof}
By repeated application of Lemma~\ref{splitter}, there is a
sequence of connected delta-matroids
$D=D_0,D_1,\ldots,D_k=H$ in which each $D_{i+1}$ is obtained
from $D_i$ by deleting or contracting one element.
For $i<k$, the ground set of $D_i$ has at least three elements.
Both terms on the right of \eqref{rec} are nonnegative, so
$b(D_{i+1})\leq b(D_i)$. This proves $b(H)\leq b(D)$.

If $H$ is proper, then $k\geq 1$. Under the additional hypothesis,
both minors in the first application of \eqref{rec} are connected.
Their values of $b$ are positive by Lemma~\ref{beta-zero-one}.
Hence $b(H)\leq b(D_1)<b(D)$.
\end{proof}

Let $D$ be a connected even delta-matroid on at least three
elements and let $e\in E(D)$. If $D\del e$ is disconnected,
then Lemma~\ref{beta-zero-one} and \eqref{rec} give
$b(D)=b(D/e)$. In this case we use the components of $D\del e$
to express $D$ as a sequence of $2$-sums. This extends the idea of using
series connections to study disconnected deletions in matroids
\cite{Bry}.

\begin{theorem}\label{split}
Let $D$ be a connected even delta-matroid and let
$e\in E(D)$. Suppose that $D\del e$ has $s\geq 2$
components $D_1,\ldots,D_s$.
Then $D$ has connected proper minors $N_1,\ldots,N_s$
such that, for $i=1,\ldots,s$,
$E(N_i)=E(D_i)\cup\{e\}$ and $N_i\del e=D_i$.
Let $p_1,\ldots,p_s$ be distinct elements outside
$E(D)$ and let $\widetilde N_i$ be obtained from
$N_i$ by relabelling $e$ as $p_i$.
Let $U_{s,s+1}$ have ground set $\{e,p_1,\ldots,p_s\}$. Then
\[
 D=U_{s,s+1}\oplus_2\widetilde N_1\oplus_2\cdots
   \oplus_2\widetilde N_s,\qquad
 b(D)=\prod_{i=1}^s b(N_i),
\]
where the 2-sums are taken successively from left to right
along $p_1,\ldots,p_s$.
\end{theorem}

\begin{proof}
For $i=1,\ldots,s$, let $X_i=E(D_i)$ and
$\F_i=\F(D_i)$. For each $K\subseteq E(D)$, write
$K_i=K\cap X_i$. Since $s\ge 2$, $D$ has at least three elements.
As $D$ is connected, $e$ is neither a loop nor a coloop.
Each $D_i$ is even. As
$D\del e=D_1\oplus\cdots\oplus D_s$, the feasible
sets of $D$ avoiding $e$ are precisely the sets of
the form
\begin{equation}\label{without-e}
    \bigcup_{i=1}^s F_i,
\end{equation}
where $F_i\in\F_i$ for $i=1,\ldots,s$.

Let $K$ be a feasible set of $D$ containing $e$ and
let $F$ be a feasible set of $D$ avoiding $e$.
By the symmetric exchange axiom and the evenness
of $D$, there exists $v\in(K\sd F)\del\{e\}$ such
that $K\sd\{e,v\}$ is feasible.
Suppose that $v\in X_i$. By \eqref{without-e},
\begin{equation}\label{exchange-component}
    K_i\sd\{v\}\in\F_i
    \quad\text{and}\quad
    K_j\in\F_j\quad\text{for all }j\ne i.
\end{equation}
Since $D_i$ is even, $K_i$ and $K_i\sd\{v\}$ cannot both be
feasible in $D_i$. Thus $i$ is the unique index for which
$K_i\notin\F_i$.

For $i=1,\ldots,s$, define
$\mathcal A_i= \{K_i:K\in\F(D),\ e\in K,\ K_i\notin\F_i\}$.
We claim that the feasible sets of $D$ containing
$e$ are precisely the sets of the form
\begin{equation}\label{allsets}
    \{e\}\cup A\cup\bigcup_{j\ne i}F_j,
\end{equation}
where $1\leq i\leq s$, $A\in\mathcal A_i$ and
$F_j\in\F_j$ for all $j\ne i$.

By \eqref{exchange-component}, every feasible set containing $e$
has the form \eqref{allsets}. Conversely, fix a set $L$ of
the form \eqref{allsets}, with index $i$ and $L_i=A$.
By the definition of $\mathcal A_i$, some feasible set $K$
contains $e$ and satisfies $K_i=A$. Choose such a $K$ minimizing
$|K\sd L|$.

Suppose that $K\ne L$. As $K_i=A\notin\F_i$, applying
\eqref{exchange-component} to $K$ gives a $v\in X_i$ with
$A\sd\{v\}\in\F_i$. By \eqref{without-e},
the set
$F=L\sd\{e,v\}=(A\sd\{v\})\cup\bigcup_{j\ne i}F_j$
is feasible. Since $K_i=L_i$ and $e\in K\cap L$, the set
$K\sd L$ is disjoint from $X_i\cup\{e\}$. In particular,
$K\sd F=(K\sd L)\cup\{e,v\}$.
Choose $u\in K\sd L$. By Lemma~\ref{strong-exchange}, there is
a $w\in(K\sd F)\del\{u\}$ such that both $K\sd\{u,w\}$ and
$F\sd\{u,w\}$ are feasible. If $w=e$, the first set avoids $e$
and its intersection with $X_i$ is $A$. If $w=v$, the second
set avoids $e$ and its intersection with $X_i$ is
$(A\sd\{v\})\sd\{v\}=A$. Both cases contradict
\eqref{without-e}, since $A\notin\F_i$.
Hence $w\in K\sd L$.
Let $K'=K\sd\{u,w\}$. Since
$u,w\in K\sd L$, we have $e\in K'$, $K'_i=A$ and
$|K'\sd L|=|K\sd L|-2$,
contradicting the minimality of $|K\sd L|$.
Thus $K=L$, which proves the claim.

Choose $R_j\in\F_j$ for each $j$ and put $R=\bigcup_{j=1}^sR_j$.
By \eqref{without-e}, $R$ is feasible in $D$.
Let $G$ be the fundamental graph of $D$ at $R$.
Since $e\notin R$, $G-e$ is the fundamental graph of
$D\setminus e$ at $R$. By Lemma~\ref{fundamental-connected}, $G$ is connected
and the components of $G-e$ have vertex sets $X_1,\ldots,X_s$.
Thus $e$ has a neighbour $v_i$ in each $X_i$.
Since $R\triangle\{e,v_i\}$ is feasible in $D$ and
$R_i\triangle\{v_i\}\notin\F_i$ by evenness, we have
$R_i\triangle\{v_i\}\in\mathcal A_i$.
Hence $\mathcal A_i\ne\varnothing$ for every $i$.

We now construct the minors. For $i=1,\ldots,s$, put
\[Y_i=\bigcup_{j\ne i}R_j,\qquad Z_i=\bigcup_{j\ne i}(X_j\del R_j)\qquad
 N_i=(D/Y_i)\del Z_i.\]
 Since $R$ contains $Y_i$
and is disjoint from $Z_i$, \eqref{fixed} gives
\[
    \F(N_i)=
    \{K\del Y_i:K\in\F(D),\
      K_j=R_j\text{ for all }j\ne i\}.
\]
By \eqref{without-e}, the feasible sets of $N_i$
avoiding $e$ are precisely the members of $\F_i$.
If $e\in K$ and $K_j=R_j$ for every $j\ne i$, then the index
in \eqref{allsets} must be $i$, since each $R_j$ belongs to
$\F_j$. Conversely, for every $A\in\mathcal A_i$, the set
$\{e\}\cup A\cup Y_i$ is feasible by \eqref{allsets}. Hence
\begin{equation}\label{feasible-Ni}
    \F(N_i)=\F_i\cup
    \{A\cup\{e\}:A\in\mathcal A_i\}.
\end{equation}
In particular, $N_i\del e=D_i$.
Since both $\F_i$ and $\mathcal A_i$ are nonempty,
$e$ is neither a loop nor a coloop of $N_i$.

Suppose that $N_i$ is disconnected.
Since $N_i\del e=D_i$ is connected, the component
of $N_i$ containing $e$ must have ground set $\{e\}$.
Indeed, otherwise deleting $e$ would leave at least
two nonempty direct summands.
As $N_i$ is even, this implies that $e$ is a loop
or a coloop, a contradiction.
Thus $N_i$ is connected.
Since $s\geq 2$, the set $E(N_i)=X_i\cup\{e\}$ is a proper
subset of $E(D)$.

Let $\widetilde N_i$ be obtained from $N_i$ by
relabelling $e$ as $p_i$. Put $P=\{p_1,\ldots,p_s\}$
and let $U_{s,s+1}$ have ground set $P\cup\{e\}$.
Set $H_0=U_{s,s+1}$ and define
$H_i=H_{i-1}\two\widetilde N_i$ for $i=1,\ldots,s$,
where the $2$-sum is taken along $p_i$.
The matroid $H_0$ is connected. Suppose that $H_{i-1}$ has
been constructed and is connected. Its ground set is
$E(H_{i-1})=\{e,p_i,\ldots,p_s\}\cup\bigcup_{j<i}X_j$.
Thus it meets $E(\widetilde N_i)$ only in $p_i$.
Both delta-matroids are connected and have at least two elements.
Hence $p_i$ is neither a loop nor a coloop in either of them.
The $2$-sum is therefore defined, and $H_i$ is connected by
Lemma~\ref{prod}.

Only the $i$th sum removes $p_i$, and no other
$\widetilde N_j$ contains $p_i$. By the definition of the
$2$-sum, the feasible sets of $H_s$ are precisely the sets of
the form
$\left(B\cup\bigcup_{i=1}^s G_i\right)\del P$,
where $B$ is a basis of $U_{s,s+1}$,
$G_i\in\F(\widetilde N_i)$ and
$p_i\in B\sd G_i$ for every $i$.
These conditions do not depend on the order of the sums.

The bases of $U_{s,s+1}$ are $P$ and
$(P\del\{p_i\})\cup\{e\}$ for $i=1,\ldots,s$.
If $B=P$, then $p_j\notin G_j$ for every $j$.
By \eqref{feasible-Ni}, the resulting feasible sets
are precisely those in \eqref{without-e}.

If $B=(P\del\{p_i\})\cup\{e\}$, then $p_i\in G_i$
and $p_j\notin G_j$ for every $j\ne i$.
By \eqref{feasible-Ni}, we have
$G_i=A\cup\{p_i\}$ for some $A\in\mathcal A_i$
and $G_j\in\F_j$ for every $j\ne i$.
The resulting feasible sets are precisely those
in \eqref{allsets} with index $i$.
These two cases exhaust the bases of $U_{s,s+1}$. Thus
$\F(H_s)=\F(D)$, and $H_s=D$.

Since $U_{s,s+1}$ is a series-parallel network,
$b(U_{s,s+1})=1$ by Lemma~\ref{beta-zero-one}.
Repeated application of Lemma~\ref{prod} gives
\[
    b(D)
    =b(U_{s,s+1})\prod_{i=1}^s b(\widetilde N_i)
    =\prod_{i=1}^s b(N_i).\qedhere
\]
\end{proof}

\begin{corollary}\label{prime}
Let $p$ be a prime and let $D$ be an even delta-matroid on at
least two elements. Then $b(D)=p$ if and only if there exists
a connected even delta-matroid $N$ on at least three elements
with $b(N)=p$ such that
\begin{enumerate}
\item $N\del u$ and $N/u$ are connected for every $u\in E(N)$, and
\item $D$ can be obtained, up to isomorphism, from $N$ by a sequence
of twists and $2$-sums with series-parallel delta-matroids.
\end{enumerate}
For every twist $H$ of such an $N$, each proper minor $J$ of
$H$ on at least two elements satisfies $b(J)<p$.
\end{corollary}

\begin{proof}
The operations in~(2) preserve $b$, so the existence of $N$
implies $b(D)=p$.

Conversely, suppose that $b(D)=p$. Then $D$ is connected by
Lemma~\ref{beta-zero-one}. We proceed by induction on $|E(D)|$.
A connected even delta-matroid on two elements has at least two
feasible sets, since otherwise each element is a loop or a coloop.
By evenness its feasible sets are either the two singletons or
the empty set and the whole ground set. In either case it is a
twist of $U_{1,2}$ and has $b=1$. Hence $|E(D)|\geq 3$.

If both $D\del u$ and $D/u$ are connected for every $u\in E(D)$,
then conditions~(1) and~(2) hold with $N=D$. Otherwise, choose $e\in E(D)$ such that $D\del e$ or $D/e$ is
disconnected. Put $D'=D$ if $D\del e$ is disconnected and
$D'=D*e$ otherwise. Since $(D*e)\del e=D/e$, in either case
$D'\del e$ is disconnected. Moreover, $D'$ is connected and
$b(D')=p$.

Let $D_1,\ldots,D_s$ be the components of $D'\del e$.
By Theorem~\ref{split}, there are connected proper minors
$N_1,\ldots,N_s$ of $D'$ such that
\[
    N_i\del e=D_i\quad\text{for }i=1,\ldots,s,
    \qquad p=\prod_{i=1}^s b(N_i).
\]
Each $N_i$ has at least two elements, so Lemma~\ref{beta-zero-one}
implies that every $b(N_i)$ is a positive integer.
As $p$ is prime, we may number the components so that $b(N_1)=p$
and $b(N_i)=1$ for $2\leq i\leq s$. Thus $N_2,\ldots,N_s$ are
series-parallel.

Relabel $e$ as $p_i$ in $N_i$ to obtain $\widetilde N_i$.
Since $|E(N_1)|<|E(D)|$, the induction hypothesis yields a
connected even delta-matroid $N$ with $b(N)=p$ satisfying~(1).
The operations in~(2) produce $\widetilde N_1$ from $N$ up to
isomorphism. Take the $2$-sum of $\widetilde N_1$ with
the series-parallel network $U_{s,s+1}$ along $p_1$. Then take
successive $2$-sums with $\widetilde N_2,\ldots,\widetilde N_s$
along $p_2,\ldots,p_s$. Theorem~\ref{split} shows that the result
is $D'$. If $D'$ was obtained by twisting $D$ by $\{e\}$, the same
twist recovers $D$.

Finally, let $A\subseteq E(N)$ and put $H=N*A$.
Since twisting preserves connectivity, $H$ is connected.
Moreover, by Lemma~\ref{twist-minors} and~(1),
both $H\del e$ and $H/e$ are connected for every
$e\in E(H)$. By \eqref{dist}, $b(H)=b(N)=p$.
Let $J$ be a proper minor of $H$ with $|E(J)|\geq 2$.
If $J$ is connected, then Corollary~\ref{connected}
gives $b(J)<b(H)=p$. Otherwise,
$b(J)=0<p$ by Lemma~\ref{beta-zero-one}.
\end{proof}

\section{Classification of even delta-matroids with $b(D)=2$ and $b(D)=3$}\label{classification}
We begin with Oxley's classification for matroids with beta invariant two or three.

\begin{lemma}[{\cite{Ox}}]
\label{oxley-small}
Let $M$ be a matroid.
\begin{enumerate}
\item $\beta(M)=2$ if and only if $M$ is a series-parallel
extension of $U_{2,4}$ or $M(K_4)$.
\item $\beta(M)=3$ if and only if $M$ is a series-parallel
extension of one of
$U_{2,5}$, $U_{3,5}$, $F_7$, $F_7^*$, $M(W_4)$ or $\mathcal W^3$.
\end{enumerate}
\end{lemma}

Recall that $\NP$ and $S_4$ have three and four elements,
respectively. In each case, the feasible sets are the
empty set and all two-element subsets of the ground set.
Let $V=V(C_5)$. By \eqref{cycle-sets},
$\F(\cy)=\{\varnothing\} \cup\{\{u,v\}:uv\in E(C_5)\} \cup\binom{V}{4}$.

\begin{lemma}\label{small-values}
We have $b(\NP)=2$ and $b(S_4)=b(\cy)=3$.
\end{lemma}

\begin{proof}
A direct computation from the definition of $q(D;x)$ gives
\begin{align*}
    q(\NP;x)
        &=4+4(x-1)=4x,\\
    q(S_4;x)
        &=7+8(x-1)+(x-1)^2=x^2+6x,\\
    q(\cy;x)
        &=11+16(x-1)+5(x-1)^2=5x^2+6x.
\end{align*}
The result follows from \eqref{dist}.
\end{proof}
The sufficiency of the conditions in Theorems~\ref{two}
and~\ref{three} follows from Lemmas~\ref{oxley-small}
and~\ref{small-values}, since twists and $2$-sums with
series-parallel delta-matroids preserve $b$.

\begin{lemma}[{\cite{EGMNV}}]\label{sp-obstruction}
Let $D$ be a connected even delta-matroid on at least two elements.
If $D$ is not series-parallel, then $D$ has a minor isomorphic to
a twist of one of $\NP$, $U_{2,4}$ or $M(K_4)$.
\end{lemma}

\begin{proof}[Proof of necessity in Theorem~\ref{two}]
Suppose that $b(D)=2$ and choose $N$ as in Corollary~\ref{prime}.
Since $b(N)=2$, Lemma~\ref{beta-zero-one} implies that $N$ is
not series-parallel. By Lemma~\ref{sp-obstruction}, $N$ has a
minor $J$ isomorphic to a twist of one of $\NP$, $U_{2,4}$ or $M(K_4)$. Thus $b(J)=2$ by \eqref{dist}, Lemmas~\ref{oxley-small}
and~\ref{small-values}.
By Corollary~\ref{prime}, no proper minor of $N$ on at least
two elements has this value. Hence $J=N$ and the conclusion holds.
\end{proof}

For $b(D)=3$, we use the following characterization of twists of matroids.

\begin{lemma}[{\cite{Duchamp}}]\label{duchamp-minor}
An even delta-matroid is a twist of a matroid if and only if it
has no minor isomorphic to a twist of $\NP$.
\end{lemma}

\begin{corollary}\label{triple-minor}
Let $D$ be an even delta-matroid and let $T\subseteq E(D)$
with $|T|=3$. Suppose that $D/u$ is a twist of a matroid
for every $u\in E(D)$. Then
\begin{equation}\label{test}
    \bigl|\{F\in\F(D):F\del T=R\}\bigr|\leq 3
\end{equation}
for every nonempty $R\subseteq E(D)\del T$.
Moreover, if $J$ is a minor of $D$ with $E(J)=T$
and is isomorphic to a twist of $\NP$, then $J=D|T$ and $\F(J)=\F_T(D)$.
\end{corollary}

\begin{proof}
For each
$R\subseteq E(D)\del T$, let
$\mathcal G_R=\{S\subseteq T:R\cup S\in\F(D)\}$.
The map $S\mapsto R\cup S$ is a bijection from $\mathcal G_R$
onto $\{F\in\F(D):F\del T=R\}$. To prove \eqref{test}, suppose
that $R$ and $\mathcal G_R$ are both nonempty.
Put $Z=E(D)\del(T\cup R)$.
Some feasible set contains $R$ and avoids $Z$, so \eqref{fixed}
gives
$\mathcal G_R=\F((D/R)\del Z)$.
For $r\in R$, the delta-matroid $(D/R)\del Z$ is a minor
of $D/r$. Since $D/r$ is a twist of a matroid, so is
$(D/R)\del Z$ by Lemma~\ref{twist-minors}. A rank-$k$
matroid on $T$ has at most $\binom{3}{k}\leq 3$ bases. Twisting
preserves the number of feasible sets, which proves \eqref{test}.

Now let $J$ be a minor on $T$ isomorphic to a twist of $\NP$.
By Lemma~\ref{minor-trace}, we can choose disjoint $Y,Z$
with $Y\cup Z=E(D)\del T$ such that \eqref{fixed} gives
$\F(J)=\mathcal G_Y$. Since $J$ has four feasible sets,
\eqref{test} forces $Y=\varnothing$. Thus $J=D|T$ and
$\F(J)=\mathcal G_{\varnothing}=\F_T(D)$.
\end{proof}

We write $ab$ for $\{a,b\}$, $abc$ for $\{a,b,c\}$, and similarly
for larger sets of distinct elements. We retain braces for singletons.
Let $D$ be an even delta-matroid such that $D/u$ is a twist
of a matroid for every $u\in E(D)$.
For any four-element set $Y\subseteq E(D)$ and any $u\in Y$,
taking $T=Y\del\{u\}$ and $R=\{u\}$ in \eqref{test} gives
\begin{equation}\label{four-bound}
    \bigl|\{F\in\F_Y(D):u\in F\}\bigr|\leq 3.
\end{equation}

\begin{lemma}\label{four}
Let $D$ be an even delta-matroid and let $a,b,c,d$ be distinct
elements of $E(D)$. Suppose that \eqref{four-bound} holds for
$Y=abcd$ and every $u\in Y$, and that $d\in F$ for some
$F\in\F_{abcd}(D)$.
\begin{enumerate}
\item If $\F_{abc}(D)=\{\varnothing,ab,ac,bc\}$, then
$abcd\notin\F(D)$ and $|\{ad,bd,cd\}\cap\F(D)|\geq 2$.
\item If $\F_{abc}(D)=\{\{a\},\{b\},\{c\},abc\}$, then
$\{d\}\in\F(D)$ and $|\{abd,acd,bcd\}\cap\F(D)|=1$.
\end{enumerate}
\end{lemma}

\begin{proof}
\noindent (1) Applying the symmetric exchange axiom to
$\varnothing$ and $F$ with respect to $d$, we obtain
$dv\in\F(D)$ for some $v\in abc$.
By relabelling $a,b,c$, we may assume that $ad\in\F(D)$.
Since $ab,ac,ad$ are three feasible subsets of $abcd$
containing $a$, \eqref{four-bound} implies that
$abcd\notin\F(D)$.

Applying the symmetric exchange axiom to $bc$ and $ad$
with respect to $d$, we deduce that at least one of
$abcd$, $bd$ and $cd$ is feasible.
Since $abcd\notin\F(D)$, either $bd$ or $cd$ is feasible.
Hence $|\{ad,bd,cd\}\cap\F(D)|\geq 2$.

\smallskip
\noindent (2) Applying the symmetric exchange axiom to
$abc$ and $F$ with respect to $d$, we obtain
$abc\sd\{d,v\}\in\F(D)$ for some $v\in abc$.
Thus at least one of $abd$, $acd$ and $bcd$ is feasible.
By relabelling $a,b,c$, we may assume that $abd\in\F(D)$.

Since $\{a\},abc,abd$ are three feasible subsets of $abcd$
containing $a$, \eqref{four-bound} implies that
$acd\notin\F(D)$. Similarly, applying \eqref{four-bound}
to the three feasible sets $\{b\},abc,abd$ gives
$bcd\notin\F(D)$. Hence $|\{abd,acd,bcd\}\cap\F(D)|=1$.

Finally, applying the symmetric exchange axiom to $\{c\}$
and $abd$ with respect to $d$, we deduce that at least one
of $\{d\}$, $acd$ and $bcd$ is feasible.
Since neither $acd$ nor $bcd$ is feasible,
$\{d\}\in\F(D)$.
\end{proof}

\begin{lemma}\label{five}
Let $D$ be an even delta-matroid and let $a,b,c,d,e$ be
distinct elements of $E(D)$. Put $X=abcde$.
Suppose that \eqref{four-bound} holds for each
$Y\in\{abce,bcde\}$ and every $u\in Y$.
\begin{enumerate}
\item If $\F_{abcd}(D)=\{\varnothing,ab,ac,bc,bd,cd\}$, then
$abde\notin\F(D)$.
\item If $\F_{abcd}(D)=\{\{a\},\{b\},\{c\},\{d\},abc,bcd\}$
and $ade\in\F(D)$, then $(D|X)*X\cong\cy$.
\end{enumerate}
\end{lemma}

\begin{proof}
\noindent (1) Suppose that $abde\in\F(D)$.
Since $abde\sd bc=acde$, applying the symmetric exchange
axiom to $abde$ and $bc$ with respect to $c$, we deduce
that at least one of $bcde$, $abce$ and $abcd$ is feasible.
Since $abcd\notin\F(D)$, there exists a feasible set
$Y\in\{abce,bcde\}$.

By hypothesis, every two-element subset of $Y\del\{e\}$
is feasible. Applying the symmetric exchange axiom to
$\varnothing$ and $Y$ with respect to $e$, we obtain
$eu\in\F(D)$ for some $u\in Y\del\{e\}$.
Thus all three two-element subsets of $Y$ containing $u$
are feasible. Since $Y$ itself is feasible,
$\bigl|\{F\in\F_Y(D):u\in F\}\bigr|\geq 4$,
contrary to \eqref{four-bound}.

\smallskip
\noindent (2) Since $abc\sd ade=bcde$, applying the symmetric
exchange axiom to $abc$ and $ade$ with respect to $d$,
we deduce that at least one of $acd$, $abd$ and $X$ is feasible.
By hypothesis, neither $acd$ nor $abd$ is feasible.
Hence $X\in\F(D)$.

Applying the symmetric exchange axiom to $X$ and $\{b\}$
with respect to $c$, we deduce that at least one of $bde$,
$abe$ and $abd$ is feasible.
Since $abd\notin\F(D)$, either $bde$ or $abe$ is feasible.
Interchanging $a$ and $d$ if necessary, we may assume that
$abe\in\F(D)$.

Since $\{a\},abc,abe$ are three feasible subsets of $abce$
containing $a$, \eqref{four-bound} implies that
$ace\notin\F(D)$. Similarly, applying \eqref{four-bound}
to the three feasible sets $\{b\},abc,abe$ gives
$bce\notin\F(D)$.
Applying the symmetric exchange axiom to $\{c\}$ and $abe$
with respect to $e$, we obtain $\{e\}\in\F(D)$, since
neither $ace$ nor $bce$ is feasible.

Applying the symmetric exchange axiom to $X$ and $\{c\}$
with respect to $b$, we deduce that at least one of $cde$,
$ace$ and $acd$ is feasible.
Since neither $ace$ nor $acd$ is feasible, $cde\in\F(D)$.
Moreover, $\{d\},bcd,cde$ are three feasible subsets of
$bcde$ containing $d$. Hence \eqref{four-bound} implies
that $bde\notin\F(D)$.

Therefore, the feasible three-element subsets of $X$ are
precisely $abc,bcd,ade,abe,cde$.
Since $D$ is even and $\{a\}\in\F(D)$, every feasible set
of $D$ has odd cardinality. Consequently,
\[
    \F_X(D)=
    \binom{X}{1}\cup\{abc,bcd,ade,abe,cde\}\cup\{X\}.
\]
By \eqref{restriction}, $\F(D|X)=\F_X(D)$.
Taking complements in $X$ gives
\[
    \F((D|X)*X)=
    \{\varnothing,ab,bc,cd,de,ae\}\cup\binom{X}{4}.
\]
Since $ab,bc,cd,de,ae$ are the edges of a $5$-cycle
with cyclic order $a,b,c,d,e$, it follows from
\eqref{cycle-sets} that $(D|X)*X\cong\cy$.
\end{proof}

\begin{proof}[Proof of necessity in Theorem~\ref{three}]
Suppose that $b(D)=3$. By Corollary~\ref{prime}, $D$ is
obtained, up to isomorphism, from a connected even delta-matroid
$N$ with $b(N)=3$ by twists and $2$-sums with series-parallel
delta-matroids, where both $N\del u$ and $N/u$ are connected
for every $u\in E(N)$. It suffices to prove that $N$ is
isomorphic to a twist of one of the six delta-matroids in
Theorem~\ref{three}.

By Corollary~\ref{prime}, for every twist $H$ of $N$ and
every minor $J$ of $H$ with $|E(J)|\geq 2$,
\begin{equation}\label{equal-three-minor}
    b(J)=3 \quad\Longrightarrow\quad J=H.
\end{equation}

Suppose first that some twist $M$ of $N$ is a matroid.
By \eqref{dist}, $\beta(M)=b(M)=3$.
By Lemma~\ref{oxley-small}(2), $M$ is a series-parallel
extension of a matroid $M_0$ isomorphic to $U_{2,5}$, $U_{3,5}$,
$F_7$, $F_7^*$, $M(W_4)$ or $\mathcal W^3$.
Since $M_0$ is a minor of $M$ with $b(M_0)=3$,
\eqref{equal-three-minor} implies that $M=M_0$.
Since $U_{3,5}\cong U_{2,5}^*$ and duality is a twist,
we may replace $U_{3,5}$ by $U_{2,5}$ and $F_7^*$ by $F_7$
up to twisting and isomorphism. Hence $N$ is isomorphic
to a twist of $U_{2,5}$, $F_7$, $M(W_4)$ or $\mathcal W^3$.

Now suppose that no twist of $N$ is a matroid.
For every $u\in E(N)$, both $N\del u$ and $N/u$ are connected
and have at least two elements. By Lemma~\ref{beta-zero-one}
and \eqref{rec}, $\{b(N\del u),b(N/u)\}=\{1,2\}$.
Let
$A=\{u\in E(N):b(N/u)=2\}$ and $H=N*A$.
By Lemma~\ref{twist-minors} and \eqref{dist}, for every
$u\in E(H)$,
\[
    b(H/u)=
    \begin{cases}
        b(N\del u)=1 & \text{if }u\in A,\\
        b(N/u)=1     & \text{if }u\notin A.
    \end{cases}
\]
Thus $b(H/u)=1$ for every $u\in E(H)$.
By Lemma~\ref{beta-zero-one}, each $H/u$ is a connected
series-parallel delta-matroid and hence, by definition,
a twist of a matroid.

Since no twist of $H$ is a matroid, Lemma~\ref{duchamp-minor}
implies that $H$ has a minor $J$ isomorphic to a twist of
$\NP$. Let $T=E(J)=abc$.
By Corollary~\ref{triple-minor}, $H$ satisfies \eqref{test},
$J=H|T$ and $\F(J)=\F_T(H)$.
Since $J$ is isomorphic to a twist of $\NP$, we have
\[
    \F_T(H)=\{\varnothing,ab,ac,bc\}
    \quad\text{or}\quad
    \F_T(H)=\{\{a\},\{b\},\{c\},abc\}.
\]
By \eqref{dist} and Lemma~\ref{small-values},
$b(H|T)=2<3=b(H)$. Hence $T\subsetneq E(H)$.
Let $F\in\F_T(H)$ and let $G_F$ be the fundamental graph
of $H$ at $F$. Since $H$ is connected, $G_F$ is connected
by Lemma~\ref{fundamental-connected}.
As $T$ is a nonempty proper subset of $E(H)$, there exists
an edge $vd\in E(G_F)$ with $v\in T$ and $d\in E(H)\del T$.
By the definition of $G_F$, $F\sd\{v,d\}\in\F(H)$.
Since $F\subseteq T$, we have
$F\sd\{v,d\}\in\F_{abcd}(H)$ and $d\in F\sd\{v,d\}$.

\smallskip
\noindent\emph{Case 1.}
$\F_{abc}(H)=\{\varnothing,ab,ac,bc\}$.

By Lemma~\ref{four}(1), $abcd$ is not feasible and at least
two of $ad,bd,cd$ are feasible.
Suppose that exactly two of $ad,bd,cd$ are feasible.
By relabelling $a,b,c$, we may assume that
$\F_{abcd}(H)=\{\varnothing,ab,ac,bc,bd,cd\}$.

Since $ab\in\F(H)$, we have $\{b\}\in\F(H/a)$.
Let $G_b$ be the fundamental graph of $H/a$ at $\{b\}$.
For every $e\in E(H)\del\{a,d\}$,
\[
    de\in E(G_b)
    \quad\Longleftrightarrow\quad
    \{b\}\sd\{d,e\}\in\F(H/a)
    \quad\Longleftrightarrow\quad
    ab\sd\{d,e\}\in\F(H).
\]
Moreover,
\[
    ab\sd\{d,e\}=
    \begin{cases}
        ad   & \text{if }e=b,\\
        abcd & \text{if }e=c,\\
        abde & \text{if }e\notin abcd.
    \end{cases}
\]
Neither $ad$ nor $abcd$ is feasible.
By Lemma~\ref{five}(1), $abde\notin\F(H)$ for every
$e\in E(H)\del abcd$.
Thus $d$ is isolated in $G_b$.
But $H/a$ is connected, so $G_b$ is connected by
Lemma~\ref{fundamental-connected}, a contradiction.

Therefore, $\{ad,bd,cd\}\subseteq\F(H)$.
Since $H$ is even and $abcd\notin\F(H)$,
$\F_{abcd}(H)=\{\varnothing,ab,ac,ad,bc,bd,cd\}$.
Hence $H|abcd\cong S_4$ by \eqref{restriction}.
By Lemma~\ref{small-values}, $b(H|abcd)=b(S_4)=3$.
It follows from \eqref{equal-three-minor} that
$H=H|abcd\cong S_4$.

\smallskip
\noindent\emph{Case 2.}
$\F_{abc}(H)=\{\{a\},\{b\},\{c\},abc\}$.

By Lemma~\ref{four}(2), $\{d\}\in\F(H)$ and
$|\{abd,acd,bcd\}\cap\F(H)|=1$.
By relabelling $a,b,c$, we may assume that $bcd\in\F(H)$.
Since $H$ is even,
$\F_{abcd}(H)=\{\{a\},\{b\},\{c\},\{d\},abc,bcd\}$.

Since $\{a\}\in\F(H)$, we have $\varnothing\in\F(H/a)$.
Let $G_\varnothing$ be the fundamental graph of $H/a$ at $\varnothing$.
Since $H/a$ is connected, $G_\varnothing$ is connected by
Lemma~\ref{fundamental-connected}.
Thus there exists an edge $de\in E(G_\varnothing)$ with
$e\in E(H)\del\{a,d\}$.
By the definition of $G_\varnothing$, $de\in\F(H/a)$. Thus $ade\in\F(H)$.
Since $abd\notin\F(H)$ and $acd\notin\F(H)$,
we have $e\in E(H)\del abcd$.
Let $X=abcde$.
By Lemma~\ref{five}(2), $(H|X)*X\cong\cy$.
By \eqref{dist} and Lemma~\ref{small-values},
$b(H|X)=b(\cy)=3$.
Hence $H=H|X$ by \eqref{equal-three-minor}, and
$H*X\cong\cy$.

Since $N=H*A$, $N$ is isomorphic to a twist of $S_4$
in Case~1 and to a twist of $\cy$ in Case~2.
\end{proof}

\section{Concluding remarks}

A natural next step is to extend the classification to $b(D)\geq 4$.
Corollary~\ref{prime} still applies when $b(D)$ is prime.
When $b(D)$ is composite, however, more than one factor in
the product $b(D)=\prod_{i=1}^s b(N_i)$ of Theorem~\ref{split}
may exceed one. For $b(D)=4$, the only such possibility is that
two factors equal two and all remaining factors equal one.
Theorem~\ref{two} describes both minors with $b(N_i)=2$.
It therefore remains to classify the connected even delta-matroids
$N$ with $b(N)=4$ for which $N\del e$ and $N/e$ are connected
for every $e\in E(N)$. In this case, \eqref{rec} allows
$b(N\del e)=b(N/e)=2$. If this occurs for some $e$, then
$b((N*A)/e)=2$ for every $A\subseteq E(N)$, so $(N*A)/e$
is never series-parallel.

For odd delta-matroids, a natural question is whether one can
obtain a similar classification for small positive values of
$[x]q(D;x)$.
By \eqref{dist}, this coefficient equals $2b(D)$ for every even
delta-matroid $D$ on at least two elements. For the odd
delta-matroid $D$ on $\{a,b\}$ with feasible sets $\varnothing$,
$\{a\}$ and $\{a,b\}$, we have $q(D;x)=x+2$.
Thus $[x]q(D;x)$ need not be even, and the identity $q(D;0)=0$
used in the proof of Lemma~\ref{prod} need not hold.

\end{document}